\documentclass{article}

\usepackage{amsmath,amsthm,titling,enumitem,amssymb,etoolbox,mathrsfs,graphicx,xcolor,cancel,tikz-cd,titlesec,hyperref,mathtools}

\hypersetup{
    colorlinks=true,
    linkcolor=blue}

\hypersetup{citecolor=blue}

\usepackage[margin=2.5cm]{geometry}
\titleformat{\subsection}[runin]
  {\normalfont\normalsize\bfseries\boldmath}
  {\normalfont\thesubsection.}{0.5em}{}[.]
\titlespacing*{\subsection}{0pt}{1.5ex}{0.5em}

\def\Z{\mathbb{Z}}

\def\R{\mathbb{R}}

\def\Curl{\operatorname{curl}}

\def\@dashint#1#2{%
    {\setbox0=\hbox{$#1{#2}{\int}$ }
    \vcenter{\hbox{$#2-$ }}\kern-.9\wd0}%
}
\def\dashint{\mathchoice
    {\@dashint\displaystyle\textstyle}%
    {\@dashint\textstyle\scriptstyle}%
    {\@dashint\scriptstyle\scriptscriptstyle}%
    {\@dashint\scriptscriptstyle\scriptscriptstyle}%
    \!\int}

\newtheoremstyle{theoremstyle}
  {6pt}{15pt}
  {\itshape}
  {}
  {\bf}
  {.}
  {1em}
  {}

\newtheoremstyle{examplestyle}
  {6pt}{15pt}
  {}
  {}
  {\bf}
  {.}
  {1em}
  {}
  
\theoremstyle{theoremstyle}
\newtheorem{thm}{Theorem}
\newtheorem{lemma}[thm]{Lemma}

\newtheorem{corollary}[thm]{Corollary}

\theoremstyle{examplestyle}

\newtheorem{remark}[thm]{Remark}

\date{}
\title{A maximal trace estimate and Hardy inequality in cylindrical geometry}
\author{Ming-Yuan Chang}

\begin{document}
\maketitle


\begin{abstract}
The classical Hardy inequality bounds a radially weighted \(L^p\) norm of a function in terms of its radial derivative, and at the critical radial power the weight requires a logarithmic correction. We show that this correction can be weakened for gradients in cylindrical geometry under the assumption that the scalar has vanishing first angular moment on each sphere transverse to the axis. For \(1\le p\le2\), we obtain a maximal trace estimate in which the radial supremum is taken inside the \(L^p\) norm. For \(p>2\), the optimal logarithmic power in the Hardy weight improves from \(p\) to \(p/2\). We also prove a weighted inequality in terms of the cumulative radial mass of the weight along each ray. As an application, we obtain a continuation criterion for the three-dimensional axisymmetric Navier–Stokes equations, assuming $\sup_{t,z}(\int^{r}_{r/2}|\Gamma|^2\frac{ds}{s})^{1/2}$ is bounded by $c\log(1/r)^{-5/4}$ near the axis, with $c>0$ sufficiently small.
\end{abstract}

\section{Introduction}
At the critical radial power, the classical Hardy inequality \cite{Har25} takes the following form
\begin{align}\label{eq:Standard Hardy}
    \int |f|^p\log(2R/r)^{-p}\,\frac{dy}{r^m}\lesssim \int|\partial_rf|^pr^{p-m}\,dy,
\end{align}
where $m\ge 2$, $r=|y|$, $p>1$, and $f\in C^\infty_c(\R^m)$ is supported in $\{r\le R\}$. More generally, for a nonnegative weight $\phi(r,\theta)$, where $\theta=y/r$, the weighted Hardy inequality \cite{Muc72} reads
\begin{align}\label{eq:Standard Hardy general weight}
    \int\phi|f|^p\,\frac{dy}{r^m}\lesssim \left(\sup_{0<a<R,\theta}\log(2R/a)^{p-1}\int_0^a\phi(s,\theta)\,\frac{ds}{s}\right)\int|\partial_r f|^p r^{p-m}\,dy.
\end{align}
Recently, Palasek \cite{Pal26} and Zhou \cite{Zho26} independently obtained an improvement in cylindrical geometry while studying conditional regularity for the axisymmetric Navier-Stokes equations, building on earlier work \cite{CFZ17,LZ17,Wei16}. In particular, they showed that for an axisymmetric $f\in C^\infty_c(\R^3)$ supported in $\{r\le R\}$,
\begin{align}\label{eq:Hardy they proved}
    \int_{\R^3} \phi(r,z)|\nabla f|^2\,\frac{dx}{r^2}\lesssim \left(\|\phi\|_\infty+\int_0^R\sup_z\phi(r,z)\frac{dr}{r}\right)\int\left|\nabla^2f\right|^2\,dx
\end{align}
Here $x=(y,z)\in\R^2\times\R$, $r=|y|$, and $\phi\ge0$.
Thus $\phi=\log(2R/r)^{-(1+\epsilon)}$ suffices for every $\epsilon>0$, whereas the classical exponent in \eqref{eq:Standard Hardy} is $2$ when $p=2$.

The key is as follows. For an axisymmetric $f$, $\frac{1}{r}\partial_r f$ is a part of the Hessian components. This directly controls the radial part of \eqref{eq:Hardy they proved}. For the axial derivatives, we have the usual trace estimate, uniform in the radius.
\begin{align}\label{eq:usual trace estimate}
    \sup_r\int |\partial_zf|^2\,dz\lesssim \int\left|\nabla^2f\right|^2\,dx
\end{align}
We investigate this gain in general cylindrical coordinates. Write $x=(y,z)=(r\theta,z)\in\R^m\times\R^n$, with $r>0$ and $\theta\in S^{m-1}$. We write $f=f(r,\theta,z)$, refer to the $z$-directions as the \textit{axial directions}, and call the subspace $0\times\R^n$ the \textit{axis}. Our first result is the following.
\begin{thm}\label{thm:maximal trace estimate}
Let $1\le p\le2$. If $f\in C^\infty_c(\R^{m+n})$ has vanishing first angular moment in the sense of \eqref{eq:Vanishing first angular moment}, then
\begin{align}
\int\int\sup_r|\nabla f|^p\,d\theta\,dz\le C_{m,n,p}\int\left|\nabla^2f\right|^pr^{p-m}\,dx
\end{align}
\end{thm}
In the axisymmetric case at $p=2$, this estimate strengthens \eqref{eq:usual trace estimate} by placing the radial supremum inside the $z$-integral. We call it a \textit{maximal trace estimate}. 

Cylindrical symmetry, or independence of $\theta$, can be relaxed to the following condition. We say that $f$ has \textit{vanishing first angular moment} if, for every $r>0,z\in\R^n$, and $j=1,\dots,m$,
\begin{align}\label{eq:Vanishing first angular moment}
    \int_{S^{m-1}}f(r,\theta,z)\theta^j\,d\theta=0 
\end{align}
where $\theta^j$ is the $j$-th component of the unit vector $\theta$. 

We next give the corresponding Hardy inequality for a general weight, in analogy with \eqref{eq:Standard Hardy general weight}:
\begin{thm}\label{thm:cylindrical hardy}
Let $1\le p<\infty$ and $\phi\ge 0$. If $f\in C^\infty_c(\R^{m+n})$ is supported in $\{r\le R\}$ and satisfies \eqref{eq:Vanishing first angular moment}, then
\begin{align}\label{eq:Cylindrical Hardy}
\int \phi|\nabla f|^p\frac{dx}{r^{m}}\le C_{m,n,p}\left(\sup_{0<a<R,\theta,z}\log(2R/a)^{\left(\frac{p}{2}-1\right)_+}\int_0^a\phi(s,\theta,z)\frac{ds}{s}\right)\int\left|\nabla^2f\right|^pr^{p-m}\,dx
\end{align}
\end{thm}
For $1\le p\le 2$, this follows directly from Theorem \ref{thm:maximal trace estimate}. For $p>2$, a logarithmic loss remains. The optimal exponent in the logarithmic weight $\phi(r)=[\log(2R/r)]^{-p/2}$ is half the classical exponent $p$ in \eqref{eq:Standard Hardy}. This gain comes from the square function nature of $L^p$ spaces.

As an application, we revisit the regularity argument for the axisymmetric Navier-Stokes equations and obtain a criterion in terms of uniform $L^2$ control of the circulation on dyadic radial intervals.
\begin{corollary}\label{cor:conditional regularity}
Let $0<T<\infty$, and let $u\in C^\infty\left([0,T)\times\R^3\right)$ be a finite-energy strong solution of the axisymmetric Navier-Stokes equations with initial data $u_0\in \mathcal{S}(\R^3;\R^3)$ and forcing $F\in C^\infty\left([0,\infty),\mathcal{S}\left(\R^3,\R^3\right)\right)$. Write $\Gamma=ru^\theta$.

There are constants $C_1,C_2>0$ depending on $T,u_0,F$ and a universal constant $c>0$ with the following property. If there is an $r_0\in(0,1)$ such that, for every $(t,z)\in(0,T)\times\R$,
\begin{align}\label{eq:smallness criterion}
    \sup_{0<r<r_0}\left(\int_{\frac{r}{2}}^{r}|\Gamma|^2(t,s,z)\,\frac{ds}{s}\right)^{1/2}\le c\left(\log \left(C_1+\frac{C_2}{r_0}\right)\right)^{-5/4},
\end{align}
then $u$ extends smoothly past $T$. In particular, \eqref{eq:smallness criterion} holds for some $r_0\in(0,1)$ if there is an $r_1>0$ such that
\begin{align}
    \left(\int_{\frac{r}{2}}^{r}|\Gamma|^2(t,s,z)\,\frac{ds}{s}\right)^{1/2}\le \frac{c}{2}(1+\log(r_1/r))^{-5/4}
\end{align}
for all $0<r<r_1$ and all $(t,z)\in(0,T)\times\R$.

\end{corollary}
Condition \eqref{eq:smallness criterion} weakens the pointwise smallness condition on $\Gamma$ used in \cite{Pal26,Zho26}. It allows radial peaks, provided their $L^2(ds/s)$ norm on each dyadic interval is small. Since the integral is taken at each fixed time and height, the location of the peaks may also vary with $z$. Section \ref{sec:application} gives the dependence of the constants.

The estimates for the $y$-derivatives and the axial derivatives improve for different reasons, so we treat them separately.

In Section \ref{sec:radial and angular derivatives} we estimate the $y$-derivatives under the first angular moment condition \eqref{eq:Vanishing first angular moment}.

In Section \ref{sec:axial derivatives} we estimate the axial derivatives. These estimates hold without \eqref{eq:Vanishing first angular moment}, but it is still convenient to treat the angular mean and the angular fluctuation separately. We consider the cases $p=2$, $1<p<2$, and $p>2$ in turn.

In Section \ref{sec:application}, we apply the estimates to the axisymmetric Navier-Stokes equations. Only the case $p=2$ is needed. Readers interested primarily in the application need only Lemma \ref{lem:maximal trace estimate for radial and angular derivatives} of Section \ref{sec:radial and angular derivatives} and the axisymmetric maximal trace estimate \eqref{eq:Maximal trace estimate p=2} of Section \ref{sec:axial derivatives}.

\paragraph*{Acknowledgments.}
The author's research was supported by the National Science Foundation under Grant No.~DMS-2424441 and by the Simons Initiative on the Geometry of Flows (Grant Award ID BD-Targeted-00017375, CF).

\paragraph*{Statement on the use of AI.}
The author had extensive mathematical discussions with ChatGPT
(OpenAI) throughout this project. ChatGPT contributed to the
development of the results and provided initial proofs of many
of them. The proofs presented here combine arguments developed
by the author and those proposed by ChatGPT. The author also
used ChatGPT to revise the exposition, check individual steps
in the proofs, and locate references. The author takes full
responsibility for the final manuscript.

\section{Radial and angular derivatives}\label{sec:radial and angular derivatives}

For $p=1$, integration along each ray from $r$ to $\infty$ gives
\begin{align*}
    \int\int\sup_r|\nabla f|\,d\theta\,dz
    \le \int\int\int|\partial_r\nabla f|\,dr\,d\theta\,dz.
\end{align*}
For $p>1$, we apply the same argument to $|\nabla f|^p$ and separate the two factors with the radial weights shown below. We will use this calculation several times.
\begin{align}\label{eq:Transform radial maximum into Dini}
    \int\int\sup_r|\nabla f|^p\,d\theta\,dz
    &\lesssim \int\int\int |\partial_r\nabla f|\,|\nabla f|^{p-1}\,dr\,d\theta\,dz\\
    &\lesssim \int|\partial_r\nabla f|^p r^{p-m}\,dx
    +\int\int\int|\nabla f|^p\,\frac{dr}{r}\,d\theta\,dz.\label{eq:radial Young inequality}
\end{align}
Since $|\partial_r\nabla f|\le |\nabla^2 f|$, the first term is controlled by the Hessian. It remains to bound the radial Dini-type integral
\begin{align}\label{eq:radial Dini-type control}
    \int\int\int|\nabla f|^p\,\frac{dr}{r}\,d\theta\,dz.
\end{align}
This integral can diverge at the axis. For $\nabla_y f$, the moment condition \eqref{eq:Vanishing first angular moment} gives the required bound. For $\nabla_z f$, we will need a further decomposition before applying \eqref{eq:Transform radial maximum into Dini}.

We now consider the radial and angular derivatives for $1<p<\infty$. Fix $z$ and regard $f$ as a function of $y=r\theta\in\R^m$, suppressing $z$ from the notation when convenient. Integrating the resulting estimate in $z$ gives the maximal trace estimate for $\nabla_y f$.

We write
\begin{align}
   \mathcal{L}_\theta f=\left(\frac{1}{r}\partial_r+\frac{\Delta_\theta}{(m-1)r^2}\right)f,
\end{align}
where $\Delta_\theta$ is the Laplace--Beltrami operator on $S^{m-1}$. Thus $\mathcal{L}_\theta f$ is the normalized trace of the Euclidean Hessian $\nabla_y^2 f$ on the tangent space to the sphere of radius $r$. In particular, $|\mathcal{L}_\theta f|^p\lesssim |\nabla_y^2 f|^p$ pointwise.

We first give a short proof of the following estimate.
\begin{lemma}\label{lem:maximal trace estimate for radial and angular derivatives}
Let $m\ge 2$ and $1<p<\infty$. If $f\in C^\infty_c(\R^m)$ has vanishing first angular moment \eqref{eq:Vanishing first angular moment}, that is, $\int_{S^{m-1}} f(r,\theta)\theta\,d\theta=0$ for every $r>0$, then
\begin{align}\label{eq:Maximal trace for radial and angular derivatives}
    \int\sup_r|\nabla_y f|^p\,d\theta
    \lesssim \int\left(\left|\partial_r^2 f\right|^p+
    \left|\mathcal{L}_\theta f\right|^p\right)r^{p-m}\,dy.
\end{align}
\end{lemma}
\begin{proof}
Applying \eqref{eq:radial Young inequality} to $\nabla_y f$ gives
\begin{align*}
    \int\sup_r|\nabla_y f|^p\,d\theta
    \lesssim \int\int |\partial_r\nabla_y f|^p r^{p-1}\,dr\,d\theta
    +\int\int|\nabla_y f|^p\,\frac{dr}{r}\,d\theta.
\end{align*}
By the divergence theorem and the moment condition, for each $i=1,\dots,m$ we have
\begin{align*}
    \int_{B(r)}\partial_{y_i}f\,dy
    =r^{m-1}\int_{S^{m-1}}f(r,\theta)\theta^i\,d\theta=0.
\end{align*}
Differentiating in $r$ shows that $\int_{S^{m-1}}\nabla_y f(r,\theta)\,d\theta=0$ for every $r>0$. The Poincar\'e inequality on $S^{m-1}$, applied to each component, gives $\|\nabla_y f(r,\cdot)\|_{L^p_\theta}\lesssim r\|\nabla_y^2 f(r,\cdot)\|_{L^p_\theta}$. Integrating its $p$-th power against $dr/r$ bounds the second term by the same weighted Hessian integral as the first.

It remains to reduce the full Hessian to the two terms in \eqref{eq:Maximal trace for radial and angular derivatives}. Since $-m<p-m<m(p-1)$, the weight $|y|^{p-m}$ belongs to $A_p(\R^m)$. Writing $\partial_{y_i}\partial_{y_j}f=R_iR_j(-\Delta_y f)$, we obtain from the weighted $L^p$ boundedness of the Riesz transforms \cite[Chapter~V, \S4, pp.~204--211]{Ste93} that
\begin{align*}
    \|\nabla_y^2 f\|_{L^p(|y|^{p-m}\,dy)}
    \lesssim \|\Delta_y f\|_{L^p(|y|^{p-m}\,dy)}.
\end{align*}
The identity $\Delta_y f=\partial_r^2 f+(m-1)\mathcal{L}_\theta f$ now gives the claim.
\end{proof}
In the planar case, Shaimerdenov and Yessirkegenov
\cite[Theorem~3.7]{SY26} proved the critical Dini bound
for radial potentials with sharp constant~$1$.
They also identified the first angular mode as the leading
mode of near-extremizers in the near-critical problem
\cite[Theorem~3.3 and Remark~3.4]{SY26}.
Under the vanishing first angular moment condition,
the planar Dini bound also follows from
\cite[Lemma~3.1]{Das26} by taking $a=0$.

We give a second proof of the Dini bound to explain the role of the moment condition \eqref{eq:Vanishing first angular moment}.

Decompose $f=\bar{f}+f^\circ$ into its angular mean and angular fluctuation, given by
\begin{align}
    \bar{f}(r,z)&=\frac{1}{|S^{m-1}|}\int_{S^{m-1}}f(r,\theta,z)\,d\theta,\label{eq:Angular mean}\\
    f^\circ(r,\theta,z)&=f(r,\theta,z)-\bar{f}(r,z)
    =\frac{1}{|S^{m-1}|}\int_{S^{m-1}}\big(f(r,\theta,z)-f(r,\omega,z)\big)\,d\omega.\label{eq:Angular fluctuation}
\end{align}
For the angular mean, the only $y$-derivative is $\partial_r\bar f$. Applying \eqref{eq:radial Young inequality} gives two terms. The first is bounded by the weighted integral of $|\partial_r^2 f|^p$. For the second, we use the cancellation of the spherical Laplacian under angular averaging,
\begin{align}\label{eq:Cancellation in angular mean}
    \frac{1}{r}\partial_r\bar{f}
    =\frac{1}{|S^{m-1}|}\int_{S^{m-1}}\frac{1}{r}\partial_r f\,d\theta
    =\frac{1}{|S^{m-1}|}\int_{S^{m-1}}
    \left(\frac{1}{r}\partial_r+\frac{\Delta_\theta}{(m-1)r^2}\right)f\,d\theta
    =\overline{\mathcal{L}_\theta f}.
\end{align}
Thus the weighted integral of $|\mathcal L_\theta f|^p$ controls the second term and proves the estimate for the angular mean.

For the angular fluctuation, the change of variables $\tau=\log(1/r)$ gives
\begin{align}
    \partial_\tau\left(\frac{f^\circ}{r}\right)
    -\left(\frac{\Delta_\theta}{m-1}+1\right)\left(\frac{f^\circ}{r}\right)
    =-r\mathcal{L}_\theta f^\circ.
\end{align}
This is a parabolic equation on $S^{m-1}$, and $f^\circ/r$ vanishes for all sufficiently negative $\tau$ by compact support. The operator $-(\Delta_\theta/(m-1)+1)$ has eigenvalue $-1$ on the constants and eigenvalue $0$ on the first spherical harmonics $\{\theta^i\}_{i=1}^m$. The definition of $f^\circ$ removes the constant mode, and \eqref{eq:Vanishing first angular moment} removes the first spherical harmonics. Thus, for every $\tau$, $f^\circ/r$ lies in the subspace on which the operator has a positive spectral gap. Parabolic $L^p$ regularity on this subspace gives
\begin{align}\label{eq:Parabolic estimate for Dini integral}
    \int\int \left(\left|\partial_\tau\frac{f^\circ}{r}\right|^p
    +\left|\nabla_\theta\frac{f^\circ}{r}\right|^p+\left|\frac{f^\circ}{r}\right|^p\right)\,d\tau\,d\theta
    \lesssim \int\int|r\mathcal{L}_\theta f^\circ|^p\,d\tau\,d\theta.
\end{align}
Returning to $r$, we have $\partial_r f^\circ=f^\circ/r-\partial_\tau(f^\circ/r)$ and $r^{-1}\nabla_\theta f^\circ=\nabla_\theta(f^\circ/r)$. Since $|d\tau|=dr/r$ and $\mathcal{L}_\theta f^\circ=\mathcal{L}_\theta f-\overline{\mathcal{L}_\theta f}$, this gives the desired Dini bound for $\nabla_y f^\circ$.

The estimates for $\partial_\tau(f^\circ/r)$ and $(\Delta_\theta/(m-1)+1)(f^\circ/r)$ continue to hold if we retain the zero eigenspace. On this eigenspace the angular operator vanishes, and the equation directly controls the time derivative. The positive spectral gap is needed for the lower-order terms in \eqref{eq:Parabolic estimate for Dini integral}.

\section{Axial derivatives}\label{sec:axial derivatives}
We prove the axial part of the maximal trace estimate in Theorem~\ref{thm:maximal trace estimate} and the corresponding weighted estimate \eqref{eq:Cylindrical Hardy}. The axial estimates hold without the first angular moment condition. We begin with cylindrically symmetric functions.

\subsection{The cylindrically symmetric case at \texorpdfstring{$p=2$}{p=2}}

We treat $p=2$ first, since several steps in the proof follow by integration by parts.

For a cylindrically symmetric function, we write $f=f(r,z)$. We will pass to general functions by estimating the angular fluctuation separately.

\begin{lemma}
Let $f\in C^\infty_c$ be cylindrically symmetric. Then
\begin{align}
    \sup_{r}\int|\nabla_z f|^2(r,z)\,dz&\le \int\int \left(\left|\frac{1}{r}\partial_r f\right|^2+|\Delta_zf|^2\right)r\,dr\,dz.\label{eq:Trace estimate p=2}\\
    \int \sup_r|\nabla_zf|^2(r,z)\,dz&\lesssim \int\int \left(\left|\frac{1}{r}\partial_r f\right|^2+|\Delta_zf|^2+|\partial_r\nabla_zf|^2\right)r\,dr\,dz.\label{eq:Maximal trace estimate p=2}
\end{align}
\end{lemma}

\begin{proof}
For the first estimate \eqref{eq:Trace estimate p=2}, we differentiate in $r$ and integrate by parts in $z$ to obtain
\begin{align*}
 -\partial_r\int|\nabla_z f|^2\,dz
 =2\int\partial_r f\,\Delta_z f\,dz
 \le \int\left(\left|\frac{\partial_r f}{r}\right|^2+|\Delta_z f|^2\right)r\,dz.
\end{align*}
Integrating from $r$ to $\infty$ and taking the supremum over $r$ gives the claim.

For the maximal estimate \eqref{eq:Maximal trace estimate p=2}, we decompose the radii into dyadic intervals $r\sim 2^{-k}$, $k\in\Z$. On each interval, we mollify in $z$ at scale $2^{-k}$ and compare the mollified trace at $r$ with its value at the axis. This gives the following three terms.
\begin{align}
    \|\nabla_zf\|_{L^2_zL^\infty_r}
    &\le \left\|\sup_k\sup_{r\sim 2^{-k}}|\nabla_zf-\nabla_zf*_z\phi_k|\right\|_{2}\label{eq:High axial frequency}\\
    &+\left\|\sup_k\sup_{r\sim 2^{-k}}|\nabla_zf(r)*_z\phi_k-\nabla_zf(0)*_z\phi_k|\right\|_{2}\label{eq:High radial frequency}\\
    &+\left\|\sup_{k}|\nabla_zf(0)*_z\phi_k|\right\|_{2}\label{eq:Maximal axial trace},
\end{align}
where $\phi_k(z)=2^{nk}\phi_0(2^kz)$ for a fixed Schwartz function $\phi_0$ with $\int\phi_0=1$. We allow $\phi_0$ to change sign and to have noncompact support so that we can use a Littlewood--Paley cutoff when $p\ne 2$.

For the first term \eqref{eq:High axial frequency}, integration along each ray gives
\begin{align*}
 &\sup_{r\sim 2^{-k}}|\nabla_z f-\nabla_z f*\phi_k|^2 \\
 &=\sup_{r\sim 2^{-k}}\left(-2\int_r^\infty
  (\partial_s\nabla_z f-\partial_s\nabla_z f*\phi_k)
  \cdot(\nabla_z f-\nabla_z f*\phi_k)\,ds\right)\\
 &\lesssim\int_{2^{-k-1}}^\infty
  |\partial_s\nabla_z f-\partial_s\nabla_z f*\phi_k|\,
  |\nabla_z f-\nabla_z f*\phi_k|\,ds .
\end{align*}
Integrating in $z$ and summing over $k$ gives
\begin{align*}
 &\left\|\sup_k\sup_{r\sim 2^{-k}}|\nabla_z f-\nabla_z f*\phi_k|\right\|_2^2 \\
 &\lesssim\sum_k\int_{2^{-k-1}}^\infty
 \|\partial_r\nabla_z f-\partial_r\nabla_z f*\phi_k\|_2\,
 \|\nabla_z f-\nabla_z f*\phi_k\|_2\,dr\\
 &\lesssim\sum_k\int_{2^{-k-1}}^\infty
  2^{-k}\|\partial_r\nabla_z f\|_2\,\|\nabla_z^2 f\|_2\,dr\\
 &\lesssim\sum_l\int_{2^{-l-1}}^{2^{-l}}
  2^{-l}\|\partial_r\nabla_z f\|_2\,\|\Delta_z f\|_2\,dr\\
 &\lesssim\int\int\big(|\partial_r\nabla_z f|^2+|\Delta_z f|^2\big)r\,dr\,dz.
\end{align*}
Here we used $\|\nabla_z^2 f\|_2=\|\Delta_z f\|_2$ and summed the dyadic weights on each interval.

For the second term \eqref{eq:High radial frequency}, we integrate from the axis to $r$ and move the axial derivative onto the kernel. This gives
\begin{align*}
 \sup_{r\sim 2^{-k}}|\nabla_z f(r)*\phi_k-\nabla_z f(0)*\phi_k|
 \le\int_0^{2^{-k+1}}|\partial_s f|*|\nabla_z\phi_k|\,ds .
\end{align*}
Since $\|\nabla_z\phi_k\|_1\lesssim 2^k$, summing over the dyadic intervals gives
\begin{align*}
 &\left\|\sup_k\sup_{r\sim 2^{-k}}|\nabla_z f(r)*\phi_k-\nabla_z f(0)*\phi_k|\right\|_2^2 \\
 &\lesssim \sum_k\left(\int_0^{2^{-k+1}}2^k\|\partial_r f\|_2\,dr\right)^2
 \lesssim \sum_k\int_0^{2^{-k+1}}2^k\|\partial_r f\|_2^2\,dr\\
 &\lesssim \sum_l\int_{2^{-l}}^{2^{-l+1}}2^l\|\partial_r f\|_2^2\,dr\\
 &\lesssim \int\int\left|\frac{\partial_r f}{r}\right|^2r\,dr\,dz .
\end{align*}

The third term \eqref{eq:Maximal axial trace} is bounded by $\|M_z(\nabla_z f(0,\cdot))\|_2$, where $M_z$ is the Hardy--Littlewood maximal operator in $z$. Its $L^2$ boundedness and \eqref{eq:Trace estimate p=2} complete the proof.
\end{proof}

\subsection{The angular fluctuation}

For general $f=f(r,\theta,z)$, write $f=\bar f+f^\circ$, with angular mean and fluctuation as in \eqref{eq:Angular mean} and \eqref{eq:Angular fluctuation}.

Applying the maximal trace estimate \eqref{eq:Maximal trace estimate p=2} to $\bar f$ gives
\begin{align*}
\int \sup_r|\nabla_z\bar{f}|^2(r,z)\,dz
&\lesssim \int\int \left(\left|\frac{1}{r}\partial_r\bar{f}\right|^2+|\Delta_z\bar{f}|^2+|\partial_r\nabla_z\bar{f}|^2\right)r\,dr\,dz\\
&\lesssim \int\int\int \left(\left|\mathcal{L}_\theta f\right|^2+|\Delta_zf|^2+|\partial_r\nabla_zf|^2\right)r\,dr\,d\theta\,dz,
\end{align*}
where the last step uses the cancellation in \eqref{eq:Cancellation in angular mean}.

For the angular fluctuation, we use the Poincar\'e inequality on the sphere.

\begin{lemma}
Let $f^\circ$ be the angular fluctuation defined in \eqref{eq:Angular fluctuation}. Then
\begin{align}
\int\int\sup_r|\nabla_zf^\circ|^2\,d\theta\,dz\lesssim 
\int
\left(
\left|\mathcal{L}_\theta f\right|^2
+|\Delta_zf|^2
+|\partial_r\nabla_zf|^2
\right)r^{2-m}\,dx.
\end{align}
\end{lemma}

\begin{proof}
By \eqref{eq:radial Young inequality}, it remains to bound
\begin{align*}
 \int\int\int|\nabla_z f^\circ|^2\,\frac{dr}{r}\,d\theta\,dz .
\end{align*}
Apply the spherical Poincar\'e inequality to $\nabla_z f^\circ$ at fixed $r,z$. This bounds the Dini integral by a constant times
\begin{align*}
 \int\int\int|\nabla_\theta\nabla_z f|^2\,\frac{dr}{r}\,d\theta\,dz
 =\int\int\int \Delta_z f\,\frac{\Delta_\theta f}{r^2}\,r\,dr\,d\theta\,dz ,
\end{align*}
where we have integrated by parts in $\theta$ and $z$. Writing
$\Delta_\theta f/r^2=(m-1)(\mathcal L_\theta f-\partial_r f/r)$, we bound the product with $\mathcal L_\theta f$ by the right-hand side of the lemma. The remaining term has the favorable sign
\begin{align}
 -(m-1)\int\int\int\Delta_z f\,\partial_r f\,dr\,d\theta\,dz
 &=\frac{m-1}{2}\int\int\int\partial_r|\nabla_z f|^2\,dr\,d\theta\,dz \notag\\
 &=-\frac{m-1}{2}\int\int|\nabla_z f(0,z)|^2\,d\theta\,dz\le0 .
\end{align}

\end{proof}

Combining the estimates for $\bar f$ and $f^\circ$ gives the following corollary.
\begin{corollary}
For every $f\in C^\infty_c$,
\begin{align}
\int\int\sup_r|\nabla_zf|^2\,d\theta\,dz\lesssim \int\left(\left|\mathcal{L}_\theta f\right|^2+|\Delta_zf|^2+|\partial_r\nabla_zf|^2\right)r^{2-m}\,dx.
\end{align}
\end{corollary}
Together with the $y$-derivative estimate \eqref{eq:Maximal trace for radial and angular derivatives}, this proves Theorem~\ref{thm:maximal trace estimate} for $p=2$. Integrating against the weight gives Theorem~\ref{thm:cylindrical hardy} in this case.

We now give the corresponding estimate for the angular fluctuation throughout the range $1<p<\infty$.

\begin{lemma}
Let $1<p<\infty$, and let $f^\circ$ be defined by \eqref{eq:Angular fluctuation}. Then
\begin{align}
\int\int\sup_r|\nabla_zf^\circ|^p\,d\theta\,dz\lesssim 
\int
\left(
\left|\mathcal{L}_\theta f\right|^p
+|\Delta_zf|^p
+|\partial_r\nabla_zf|^p
\right)r^{p-m}\,dx.
\end{align}
\end{lemma}
\begin{proof}
As in \eqref{eq:Transform radial maximum into Dini}, we bound the left-hand side by a constant times
\begin{align*}
 \int\int\int|\partial_r\nabla_z f|^p r^{p-1}\,dr\,d\theta\,dz
 +\int\int\int|\nabla_z f^\circ|^p\,\frac{dr}{r}\,d\theta\,dz .
\end{align*}
If we include the Hessian components $r^{-1}\nabla_\theta\nabla_z f$ on the right, the spherical Poincar\'e inequality bounds the second term directly. We show that the three terms in the statement suffice.

Let $P_{\le r^{-1}}$ denote a smooth Littlewood--Paley projection in $z$ to frequencies $\lesssim r^{-1}$. With a slight abuse of notation, we write $P_{\le k}$ for the cutoff at frequency $2^k$ when $k$ is a dyadic index. In both conventions, omitting $\le$ denotes a projection to the corresponding frequency band. For the high frequencies, we have
\begin{align*}
\int\int\int|\nabla_z(f^\circ-P_{\le r^{-1}}f^\circ)|^p\frac{dr}{r}\,d\theta\,dz\lesssim \int\int\int|\Delta_zf|^pr^{p-1}\,dr\,d\theta\,dz.
\end{align*}
For the low frequencies, fix $z$ and write $g(r,\theta)=\nabla_z P_{\le r^{-1}} f^\circ(r,\theta,z)$. Integrating in $r$ and using the definition of $\mathcal L_\theta$, we obtain, for $r_0>0$,
\begin{align}
 \int|g(r_0,\theta)|^p\,d\theta
 &=-p\int_{r_0}^\infty\int \partial_r g\cdot g|g|^{p-2}\,d\theta\,dr\notag\\
 &=-p\int_{r_0}^\infty\int r\mathcal L_\theta g\cdot g|g|^{p-2}\,d\theta\,dr\notag\\
 &\quad+\frac{p}{m-1}\int_{r_0}^\infty\int
       \Delta_\theta g\cdot g|g|^{p-2}\,d\theta\,\frac{dr}{r}\notag\\
 &\le C\int_{r_0}^\infty\int|\mathcal L_\theta g|^p r^{2p-1}\,d\theta\,dr
   -c\int_{r_0}^\infty\int|g|^p\,d\theta\,\frac{dr}{r}.
\end{align}
The last line uses the spherical estimate $\int(-\Delta_\theta g)\cdot g|g|^{p-2}\,d\theta\ge c\int|g|^p\,d\theta$ for $g$ of mean zero. We drop the nonnegative trace at $r_0$, let $r_0\downarrow0$, and integrate in $z$ to obtain
\begin{align*}
 \int\int\int|\nabla_z P_{\le r^{-1}} f^\circ|^p\,\frac{dr}{r}\,d\theta\,dz
 &\lesssim\int\int\int|\nabla_z P_{\le r^{-1}}\mathcal L_\theta f|^p r^{2p-1}\,dr\,d\theta\,dz\\
 &\quad+\int\int\int|\nabla_z(r^{-1}\partial_r P_{\le r^{-1}})f|^p r^{2p-1}\,dr\,d\theta\,dz .
\end{align*}
The first term is controlled by $\|\nabla_z P_{\le r^{-1}}\|_{p\to p}\lesssim r^{-1}$. For the second, differentiating the cutoff in $r$ localizes its multiplier to axial frequencies comparable to $r^{-1}$, which gives $\|\nabla_z(r^{-1}\partial_r P_{\le r^{-1}})f\|_p\lesssim r^{-1}\|\Delta_z f\|_p$.
\end{proof}

\subsection{The trace at the axis for \texorpdfstring{$1<p\le 2$}{1<p<=2}}

Most of the estimates above extend to $1<p<\infty$. Two parts of the argument depend on $p$.

First, for cylindrically symmetric $f$, the estimates of \eqref{eq:High axial frequency} and \eqref{eq:High radial frequency} extend to $1<p<\infty$ by the same dyadic summations. The remaining term \eqref{eq:Maximal axial trace} requires control of the trace at the axis. We prove the trace bound for $1<p\le 2$. For $p>2$, the analogue of \eqref{eq:Trace estimate p=2} fails, and we will prove a weighted estimate instead.

Second, for the angular fluctuation, the integration by parts in the $p=2$ proof is special to that exponent. The low-frequency argument above provides the estimate for general $p$.

We turn to \eqref{eq:Maximal axial trace}. For $1<p\le 2$, the trace at $r=0$ is controlled by $\partial_r f/r$ and $\Delta_z f$. To see the distinction between $r=0$ and a fixed $r_0>0$, consider a function of amplitude $A$ localized near $r_0$ on a radial scale $N_r^{-1}\ll r_0$, with axial frequency $N_z$. Up to constants depending on $r_0$, the two sides of the proposed trace estimate at $r_0$ have sizes $A^pN_z^p$ and $A^p(N_r^p+N_z^{2p})N_r^{-1}$, respectively. Taking $N_r=N_z^2$ and letting $N_z\to\infty$ rules out the estimate for $p<2$.

At the axis, the radial weights also scale with $N_r^{-1}$. The same calculation gives $A^pN_z^p\lesssim A^p(N_r^{2p}+N_z^{2p})N_r^{-p}$, which is consistent with the following estimate.
\begin{lemma}
Let $1<p\le 2$, and let $f\in C^\infty_c$ be cylindrically symmetric. Then
\begin{align}
\int|\nabla_zf|^p(0,z)\,dz\lesssim \int \left(\left|\frac{\partial_r f}{r}\right|^p+|\Delta_zf|^p\right)r^{p-m}\,dx.
\end{align}
\end{lemma}
\begin{proof}
Let $P_k$ denote the axial Littlewood--Paley projection to frequencies of size $2^k$. By the square function theorem and the embedding $\ell^p\subseteq\ell^2$ for $p\le 2$,
\begin{align*}
 \|\nabla_z f(0,\cdot)\|_p^p
 &\lesssim \int\left(\sum_k|\nabla_z P_k f(0,z)|^2\right)^{p/2}dz
 \le \sum_k\|\nabla_z P_k f(0,\cdot)\|_p^p .
\end{align*}
Fix $k$. Integrating the block from $0$ to $r$ gives, for $2^{-k}<r<2^{-k+1}$,
\begin{align*}
 |\nabla_z P_k f(0,z)|^p
 \lesssim |\nabla_z P_k f(r,z)|^p
       +2^{(1-p)k}\int_0^{2^{-k+1}}|\partial_s\nabla_zP_k f(s,z)|^p\,ds .
\end{align*}
Averaging over $2^{-k}<r<2^{-k+1}$ and applying Bernstein's inequalities in $z$, we obtain
\begin{align*}
 \|\nabla_zP_k f(0,\cdot)\|_p^p
 &\lesssim 2^{(1-p)k}\int_0^{2^{-k+1}}\|\partial_r\nabla_z P_k f\|_p^p\,dr
         +2^k\int_{2^{-k}}^{2^{-k+1}}\|\nabla_zP_k f\|_p^p\,dr\\
 &\lesssim 2^k\int_0^{2^{-k+1}}\|\partial_r f\|_p^p\,dr
         +2^{(1-p)k}\int_{2^{-k}}^{2^{-k+1}}\|\Delta_z f\|_p^p\,dr .
\end{align*}

Summing over $k$ gives
\begin{align}\label{eq:sum of littlewood paley piece at the axis}
 \sum_k\|\nabla_zP_k f(0,\cdot)\|_p^p
 \lesssim\int\int\left(\left|\frac{\partial_r f}{r}\right|^p+|\Delta_z f|^p\right)r^{p-1}\,dr\,dz .
\end{align}
\end{proof}

Together with the $L^p$ maximal theorem in $z$, the trace lemma controls \eqref{eq:Maximal axial trace} for $1<p\le 2$.

\subsection{The logarithmic Hardy estimate for \texorpdfstring{$p>2$}{p>2}}
For $p>2$, even the trace at the axis can fail to satisfy the preceding estimate. The single frequency block considered above does not detect the failure. Consider instead $K$ lacunary blocks of amplitude $A_l$ and frequency scale $N_l=2^l$ in both the radial and axial variables. Take
\begin{equation}\label{eq:lacunary example}
 f(r,z)=\eta(z)\sum_{l=1}^K A_l\chi(N_l r)\sin(N_lz_1),
\end{equation}
with smooth compactly supported cutoffs $\chi,\eta$, where $\chi=1$ on $[0,1]$, $\chi=0$ on $[2,\infty)$, and $\eta=1$ on $[0,2\pi]^n$. At the axis the Littlewood--Paley square function gives
\begin{align}
 \|\nabla_z f(0,\cdot)\|_p^p\asymp
 \left(\sum_{l=1}^K |A_lN_l|^2\right)^{p/2}.
\end{align}
On the right-hand side, splitting the radial integral into shells $N_k^{-1}\le r\le 2N_k^{-1}$ bounds the Hessian integral by a constant times
\begin{align*}
 \sum_{k=1}^K N_k^{-p}\left(\sum_{l=1}^k|A_l N_l^2|^2\right)^{p/2}.
\end{align*}
The last summand also controls $r<N_K^{-1}$. Choose $A_l=N_l^{-1}$, so that $A_k^2N_k^4\gtrsim\sum_{l<k}A_l^2N_l^4$. The sum above is then comparable to
\begin{align*}
 \sum_{k=1}^K|A_kN_k|^p=K,
\end{align*}
whereas the $p$-th power of the trace norm is comparable to $K^{p/2}$. Thus the trace estimate fails for $p>2$.

The same example shows that the logarithmic power $p/2$ is optimal. On $2^{-k-1}<r<2^{-k}$, $1\le k\le K$, the first $k$ blocks of $\partial_{z_1}f$ have unit amplitude on $[0,2\pi]^n$. Orthogonality on this cube gives $\|\nabla_z f(r,\cdot)\|_p^p\gtrsim k^{p/2}$. For a weight of power $\beta<p/2$, the shells $K/2\le k\le K$ contribute at least a constant times $K^{1+p/2-\beta}$, while the Hessian integral is $O(K)$. At $\beta=p/2$, the model sum is
\begin{align*}
 \sum_{k\ge1} k^{-p/2}
 \left(\sum_{l=1}^{\min(k,K)}|A_lN_l|^2\right)^{p/2},
\end{align*}
which is controlled by the discrete Hardy inequality used below.

We first treat the logarithmic weight for cylindrically symmetric $f$ supported in $\{r\le R\}$. We then pass to a general weight. For the logarithmic weight we claim that
\begin{align}
 &\int\int_0^R[\log(2R/r)]^{-p/2}|\nabla_z f(r,z)|^p\,\frac{dr}{r}\,dz \notag\\
 &\qquad\lesssim \int\int_0^R\left(\left|\frac{\partial_r f}{r}\right|^p+|\Delta_z f|^p+
                 |\partial_r\nabla_z f|^p\right)r^{p-1}\,dr\,dz .
\end{align}
By the decomposition used for the maximal trace estimate, it remains to bound the following low-frequency contribution at the axis.
\begin{align*}
 \int\int_0^R[\log(2R/r)]^{-p/2}
 \big|P_{\le r^{-1}}\nabla_z f(0,z)\big|^p\,\frac{dr}{r}\,dz .
\end{align*}
By scaling we may take $R=1$. Decomposing the radial integral into dyadic intervals $r\sim 2^{-k}$ reduces the claim to the following estimate.
\begin{lemma}
Let $p>2$, and let $f\in C^\infty_c$ be cylindrically symmetric and supported in $\{r\le1\}$. Then
\begin{align}
\int \sum_{k\ge 1} k^{-\frac{p}{2}}\left|\nabla_z P_{\le k}f\right|^p(0,z)\,dz\lesssim \int \left(\left|\frac{\partial_r f}{r}\right|^p+|\Delta_zf|^p\right)r^{p-m}\,dx.\label{eq:logarithmic bound for the low frequency trace}
\end{align}
\end{lemma}
\begin{proof}
By linearity we first treat $P_{\le 0}f$, the part at frequencies $\lesssim 1$. Since $f(1,\cdot)=0$,
\[
 \|\nabla_z P_{\le 0}f(0,\cdot)\|_p
 \lesssim\int_0^1\|\partial_r f\|_p\,dr
 \lesssim\left(\int_0^1\|\partial_r f\|_p^p\,\frac{dr}{r}\right)^{1/p}.
\]
The weights $k^{-p/2}$ are summable. For the high frequencies, the square function theorem at $r=0$ gives, with $q=p/2>1$,
\begin{align*}
 \sum_{k\ge1}k^{-q}\|\nabla_z (P_{\le k}-P_{\le 0}) f(0,\cdot)\|_p^p
 \lesssim \int\sum_{k\ge1}k^{-q}
     \left(\sum_{k'=1}^k|\nabla_z P_{k'} f(0,z)|^2\right)^q dz .
\end{align*}
At each $z$, set $a_{k'}=|\nabla_zP_{k'} f(0,z)|^2$. The discrete Hardy inequality reads
\begin{align}
 \sum_{k\ge1} k^{-q}\left(\sum_{k'=1}^k a_{k'}\right)^q
 \lesssim \sum_{k\ge1}a_k^q .
\end{align}
Combining this with \eqref{eq:sum of littlewood paley piece at the axis}, which holds for all $1<p<\infty$, proves the lemma. For completeness, put $s_k=\sum_{k'=1}^k a_{k'}$. Summation by parts and H\"older's inequality give
\begin{align*}
 \sum_{k=1}^N k^{-q}s_k^q
 &\lesssim\sum_{k=1}^N k^{1-q}s_k^{q-1}a_k\\
 &\le\left(\sum_{k=1}^N k^{-q}s_k^q\right)^{1-1/q}
       \left(\sum_{k=1}^N a_k^q\right)^{1/q}.
\end{align*}
Here $s_0=0$ and $\sum_{j=k}^N j^{-q}\lesssim k^{1-q}$, uniformly in $N$. Let $N\to\infty$.
\end{proof}

We next prove the estimate for a radial weight $\phi=\phi(r)$. Writing $\Phi(r)=\int_0^r\phi(s)\,ds/s$, we claim that
\begin{align}
 &\int\int_0^R\phi(r)|\nabla_z f(r,z)|^p\,\frac{dr}{r}\,dz \notag\\
 &\quad\lesssim
  \left(\sup_{0<a<R}[\log(2R/a)]^{p/2-1}\Phi(a)\right)
  \int\int_0^R\left(\left|\frac{\partial_r f}{r}\right|^p+|\Delta_z f|^p
       +|\partial_r\nabla_z f|^p\right)r^{p-1}\,dr\,dz .
\end{align}
As before, it remains to bound
\begin{align*}
 \int\int_0^R\phi(r)|P_{\le r^{-1}}\nabla_z f(0,z)|^p\,\frac{dr}{r}\,dz .
\end{align*}
Since $\phi$ is independent of $z$, we may take the $L^p_z$ norm first. With compatible smooth cutoffs, the square function theorem reduces the estimate to a bound for
\begin{align*}
 \int\int_0^R\phi(r)S(r,z)^p\,\frac{dr}{r}\,dz,\qquad
 S(r,z)^2=\int_0^{r^{-1}}|P_\lambda\nabla_z f(0,z)|^2\,\frac{d\lambda}{\lambda},
\end{align*}
where $P_\lambda$ projects to axial frequencies of size $\lambda$.

At each $z$, integration by parts in $r$ gives
\begin{align*}
 \int_0^R S(r,z)^p\,d\Phi(r)
 &=\Phi(R)S(R,z)^p\\
 &\quad+\frac p2\int_0^R\Phi(r)S(r,z)^{p-2}
       |P_{r^{-1}}\nabla_z f(0,z)|^2\,\frac{dr}{r}.
\end{align*}
The boundary term at $R$ involves only frequencies $\lesssim R^{-1}$ and could be estimated separately as in \eqref{eq:High radial frequency}. We keep it so that it cancels in the next integration by parts. Set $w(r)=[\log(2R/r)]^{1-p/2}$ and $C_\phi=\sup_{0<a<R}\Phi(a)/w(a)$. Since $S$ is nonincreasing in $r$, we can use $\Phi\le C_\phi w$ in both terms to obtain
\begin{align*}
 \int_0^R S(r,z)^p\,d\Phi(r)
 &\le C_\phi\,w(R)S(R,z)^p\\
 &\quad+C_\phi\int_0^R w(r)\big(-\partial_r S(r,z)^p\big)\,dr .
\end{align*}
Integrating back cancels the boundary term at $R$. Since $w(0)=0$ and $w(R)=(\log 2)^{1-p/2}$, integrating in $z$ gives
\begin{align}
 \int\int_0^R S(r,z)^p\,d\Phi(r)\,dz
 \le C_\phi\left(\frac p2-1\right)
 \int\int_0^R [\log(2R/r)]^{-p/2} S(r,z)^p\,\frac{dr}{r}\,dz .
\end{align}

The square function theorem and the logarithmic trace estimate \eqref{eq:logarithmic bound for the low frequency trace} give the claim for a radial weight. For $\phi=\phi(r,z)$, we first take the supremum over larger radii. Writing $H(r,z)=\sup_{\ell\ge r}|P_{\le\ell^{-1}}\nabla_z f(0,z)|^p$, we have
\begin{align*}
 \int\int_0^R \phi(r,z)|P_{\le r^{-1}}\nabla_z f(0,z)|^p\,\frac{dr}{r}\,dz
 \le\int\int_0^R\phi(r,z)H(r,z)\,\frac{dr}{r}\,dz .
\end{align*}
For each $z$, $H$ is nonincreasing in $r$. Put $\Phi(r,z)=\int_0^r\phi(s,z)\,ds/s$ and $C_\phi=\sup_{0<a<R,\,z}\Phi(a,z)/w(a)$. Integration by parts against $-d_rH$ gives
\begin{align}
 \int_0^R H(r,z)\,d_r\Phi(r,z)
 &=\Phi(R,z)H(R,z)+\int_{(0,R]}\Phi(r,z)\,(-d_rH(r,z)) \notag\\
 &\le C_\phi\left[w(R)H(R,z)+\int_{(0,R]}w(r)\,(-d_rH(r,z))\right].
\end{align}

Integrating back as above and then integrating in $z$, we obtain
\begin{align*}
 \int\int_0^R\phi(r,z)H(r,z)\,\frac{dr}{r}\,dz
 &\lesssim C_\phi\int\int_0^R[\log(2R/r)]^{-p/2}H(r,z)\,\frac{dr}{r}\,dz\\
 &\lesssim C_\phi\int\int_0^R[\log(2R/r)]^{-p/2}
      |P_{\le 2r^{-1}}\nabla_z f(0,z)|^p\,\frac{dr}{r}\,dz .
\end{align*}
The last inequality follows from the maximal theorem in $z$ applied to $P_{\le 2r^{-1}}\nabla_z f(0,\cdot)$. The logarithmic trace estimate controls the resulting integral.

For $\phi=\phi(r,\theta,z)$, the angular mean of $f$ only sees the angular average of $\phi$, which satisfies the same cumulative-mass bound. For $f^\circ$, take out the factor $\sup_{\theta,z}\int_0^R\phi(s,\theta,z)\,ds/s$ and apply the maximal trace estimate for the fluctuation. Together with the estimate for radial and angular derivatives in Section~\ref{sec:radial and angular derivatives}, this proves \eqref{eq:Cylindrical Hardy} for $p>2$.

\begin{remark}
There is a variant of Theorem~\ref{thm:cylindrical hardy} that uses fewer components of the Hessian if we also allow the factor $\|\phi\|_\infty=\sup_{r\le R,\theta,z}|\phi|$. For bounded weights such as the logarithmic powers considered above, this gives another useful form of the estimate.

With $\|\phi\|_\infty$ available, we can use the radial Dini-type integral \eqref{eq:radial Dini-type control} directly. This avoids the one-dimensional Sobolev estimate used to take a radial supremum. For every contribution except the low-frequency trace at the axis \eqref{eq:Maximal axial trace}, the argument gives a Dini-type bound. Collecting these bounds, we obtain, for $1<p<\infty$,
\begin{align}
 &\int\phi|\nabla_z f|^p\,\frac{dx}{r^m}\notag\\
 &\quad\lesssim\left(\|\phi\|_\infty+
 \sup_{0<a<R,\,\theta,z}[\log(2R/a)]^{(p/2-1)_+}
 \int_0^a\phi(s,\theta,z)\,\frac{ds}{s}\right)
 \int\big(|\mathcal L_\theta f|^p+|\Delta_z f|^p\big)r^{p-m}\,dx .
\end{align}

If $f$ has vanishing first angular moment as in \eqref{eq:Vanishing first angular moment}, the angular mean identity \eqref{eq:Cancellation in angular mean} and the fluctuation estimate \eqref{eq:Parabolic estimate for Dini integral} give
\begin{align}
\int \phi|\nabla_y f|^p\frac{dx}{r^{m}}\le C\|\phi\|_\infty\int|\mathcal{L}_\theta f|^pr^{p-m}\,dx.
\end{align}

\end{remark}

\section{Application to the axisymmetric Navier--Stokes equations}\label{sec:application}

We apply the cylindrical Hardy inequality \eqref{eq:Cylindrical Hardy} to prove Corollary~\ref{cor:conditional regularity}. Here we need only the maximal trace estimate for axisymmetric scalars at $p=2$. Write $b=u^r e_r+u^z e_z$. In cylindrical coordinates the system reads
\begin{equation*}
\begin{dcases}
\partial_tu^r+(b\cdot\nabla)u^r-\Delta u^r+\dfrac{u^r}{r^2}-\dfrac{(u^\theta)^2}{r}+\partial_rp=F^r,\\
\partial_tu^\theta+(b\cdot\nabla)u^\theta-\Delta u^\theta+\dfrac{u^\theta}{r^2}+\dfrac{u^r u^\theta}{r}=F^\theta,\\
\partial_tu^z+(b\cdot\nabla)u^z-\Delta u^z+\partial_zp=F^z,\\
\partial_ru^r+\dfrac{u^r}{r}+\partial_zu^z=0.
\end{dcases}
\end{equation*}
We may take $F$ and the pressure to be axisymmetric by averaging the equation over rotations about the axis.

Suppose that for $0<r\le r_0$, uniformly in $0<t<T$ and $z\in\R$, we have
\begin{align}\label{eq:smallness assumption}
 \left(\int_{r/2}^r|u^\theta(t,s,z)|^2s\,ds\right)^{1/2}\le\epsilon.
\end{align}
Since $\Gamma=ru^\theta$, the left-hand side is the dyadic norm in \eqref{eq:smallness criterion}. We determine how small $\epsilon$ must be in terms of $T,u_0,F$ and $r_0$. Let $\omega=\Curl u$, $\Omega=\omega^\theta/r$ and $J=\omega^r/r$. Then
\begin{align}
\begin{dcases}
\partial_t\Omega+(b\cdot\nabla)\Omega-\left(\Delta+\dfrac{2}{r}\partial_r\right)\Omega
     =-2\dfrac{u^\theta}{r}J+G^\theta,\\
\partial_tJ+(b\cdot\nabla)J-\left(\Delta+\dfrac{2}{r}\partial_r\right)J
     =\left(\omega^r\partial_r+\omega^z\partial_z\right)\dfrac{u^r}{r}+G^r,
\end{dcases}
\end{align}
where $G^\theta=(\Curl F)^\theta/r$ and $G^r=(\Curl F)^r/r$. Following \cite{Wei16}, we balance the two energy estimates with a parameter $\delta>0$. All spatial integrals below use three-dimensional volume measure unless another measure is indicated. Testing by $\Omega$ and $J$, respectively, we integrate by parts in the stretching term of the $J$ equation, as in \cite[Section~3]{Wei16}. We obtain
\begin{equation}
\begin{aligned}
 \tfrac12\partial_t\|\Omega\|_2^2+\tfrac12\|\nabla\Omega\|_2^2
 &\lesssim \delta^{-1/2}\int \frac{|u^\theta|}{r}|J|^2
       +\delta^{1/2}\int\frac{|u^\theta|}{r}|\Omega|^2
       +\|G^\theta\|_{\dot H^{-1}}^2,\\
 \tfrac12\partial_t\|J\|_2^2+\tfrac12\|\nabla J\|_2^2
 &\lesssim \int |u^\theta|^2\left|\nabla\frac{u^r}{r}\right|^2+\|G^r\|_{\dot H^{-1}}^2.
\end{aligned}
\end{equation}

We use two Hardy inequalities to bound the terms involving $u^\theta$.
\begin{lemma}
Let $f$ be a smooth axisymmetric scalar. At each fixed time, for every $R>0$,
\begin{align}
 \int\frac{|u^\theta|}{r}|f|^2
 &\lesssim K_1(R)\int|\partial_r f|^2+
  \frac{\|\Gamma\|_\infty+K_1(R)}{R^2}\int_{r\ge R/2}|f|^2,\label{eq:lose 2}\\
 \int|u^\theta|^2|\nabla f|^2
 &\lesssim K_2(R)\int|\nabla^2 f|^2+
  \frac{\|\Gamma\|_\infty^2}{R^2}\int_{r\ge R}|\nabla f|^2,\label{eq:lose 1/2}
\end{align}
where
\begin{align}\label{eq:definitions for K_i}
 K_1(R)=\sup_{z,\,0<r<R}\log(R/r)\int_0^r|u^\theta(s,z)|\,ds,\qquad
 K_2(R)=\sup_z\int_0^R |u^\theta(s,z)|^2s\,ds.
\end{align}
\end{lemma}
For \eqref{eq:lose 2}, take a radial cutoff equal to one on $r\le R/2$ and zero for $r\ge R$, with derivative bounded by $C/R$. Apply \eqref{eq:Standard Hardy general weight} to the cutoff times $f$ with weight $s|u^\theta(s,z)|\mathbf{1}_{s<R/2}$ at fixed $z$. On $s\le R/2$ the logarithms $\log(2R/s)$ and $\log(R/s)$ are comparable, so the weight constant is bounded by $C K_1(R)$. For \eqref{eq:lose 1/2}, integrate first in $r<R$ and use the maximal trace estimates \eqref{eq:Maximal trace for radial and angular derivatives} and \eqref{eq:Maximal trace estimate p=2} for the radial and axial derivatives of $f$. In both estimates the exterior term follows from $|u^\theta|\le\|\Gamma\|_\infty/r$.

We now split at a time-dependent radius $R(t)\le r_0$ and write $K_i(t)=K_i(R(t))$. Multiplying the $\Omega$ estimate by $\delta$ and adding the $J$ estimate, we use \eqref{eq:lose 2}--\eqref{eq:lose 1/2} and the elliptic bound $\|\nabla^2(u^r/r)\|_2\lesssim\|\partial_z\Omega\|_2$ from \cite[Lemma~2.1]{Wei16}. This gives
\begin{align}
 &\partial_t\big(\|J\|_2^2+\delta\|\Omega\|_2^2\big)+\|\nabla J\|_2^2+\delta\|\nabla\Omega\|_2^2\notag\\
 &\lesssim \delta^{1/2}K_1(t)\|\nabla J\|_2^2+
      \big(\delta^{3/2}K_1(t)+K_2(t)\big)\|\nabla\Omega\|_2^2\notag\\
 &\quad+\delta^{1/2}\frac{\|\Gamma\|_\infty+K_1(t)}{R(t)^2}
       \int_{r\ge R(t)/2}\big(|J|^2+\delta|\Omega|^2\big)
       +\frac{\|\Gamma\|_\infty^2}{R(t)^2}\int_{r\ge R(t)}
                 \left|\nabla\frac{u^r}{r}\right|^2\notag\\
 &\quad+\|G^r\|_{\dot H^{-1}}^2+\delta\|G^\theta\|_{\dot H^{-1}}^2.
\end{align}
To absorb the gradient terms, we need $\delta^{1/2}K_1(t)$ and $K_2(t)/\delta$ to be sufficiently small for every $t$, with the same $\delta$. This requires
\begin{align}\label{eq:Necessary conditions for K_i}
 K_1(t)^2K_2(t)\lesssim 1.
\end{align}

The dyadic assumption \eqref{eq:smallness assumption} controls the integrals only down to a positive radius. Summing over dyadic intervals between $r_*$ and $r$, for $0<r_*\le r\le r_0$, gives
\begin{align*}
 \int_{r_*}^r |u^\theta|^2s\,ds&\lesssim \epsilon^2\log(2r/r_*),\\
 \int_{r_*}^r |u^\theta|\,ds&\lesssim \epsilon\log(2r/r_*).
\end{align*}
To control the smaller radii we follow the idea of \cite{Wei16} and use the dynamics. At each fixed time let
$P(r,z)=\big(\int_0^r|u^\theta(s,z)|^2\,ds/s\big)^{1/2}$.
\begin{lemma}
We have $\|P\|_\infty\lesssim\|\nabla u\|_2^{1/2}\|J\|_2^{1/2}$.
\end{lemma}
\begin{proof}
Integrating in $z$ gives
\begin{align*}
 P(r,z)^2
 &=2\int_0^r\int_{-\infty}^z
     u^\theta(s,z')\,\partial_{z'}u^\theta(s,z')\,dz'\,\frac{ds}{s}\\
 &\lesssim\left\|\frac{u^\theta}{r}\right\|_2
            \left\|\frac{\partial_z u^\theta}{r}\right\|_2.
\end{align*}
Here $\partial_z u^\theta/r=-J$ and $|u^\theta/r|\le|\nabla u|$.
\end{proof}
The definition of $P$ gives
\begin{align*}
 \int_0^{r_*}|u^\theta|^2s\,ds&\lesssim \|P\|_\infty^2r_*^2,\\
 \int_0^{r_*}|u^\theta|\,ds&\lesssim \|P\|_\infty r_* .
\end{align*}
Balancing the small-radius and dyadic bounds gives the splitting radius $r_*=\epsilon/\|P\|_\infty$. If $P=0$ the swirl vanishes at that time, and we take $r_*=\infty$. Thus for $0<r\le r_0$,
\begin{equation}
\begin{aligned}
 \int_0^r|u^\theta|^2s\,ds
 &\lesssim\begin{cases}
    \|P\|_\infty^2 r^2,&r\le r_*,\\
    \epsilon^2(1+\log(r/r_*)),&r\ge r_*,
 \end{cases}\\
 \int_0^r|u^\theta|\,ds
 &\lesssim\psi(r):=\begin{cases}
    \|P\|_\infty r,&r\le r_*,\\
    \epsilon(1+\log(r/r_*)),&r\ge r_* .
 \end{cases}
\end{aligned}
\end{equation}

We use \eqref{eq:Necessary conditions for K_i} to choose $R(t)$. For $R\le e r_*$ the bounds above give $K_1(R)\lesssim\epsilon$ and $K_2(R)\lesssim\epsilon^2$. For $e r_*<R\le r_0$, the maximum of $\log(R/r)\psi(r)$ occurs at $r=(r_*R/e)^{1/2}$ and equals $\tfrac14\epsilon(1+\log(R/r_*))^2$. Hence in this range
\begin{align}
 K_1(R)^2K_2(R)
 &\lesssim \epsilon^2(1+\log(R/r_*))^4\,
           \epsilon^2(1+\log(R/r_*))
  =\epsilon^4(1+\log(R/r_*))^5 .
\end{align}
We therefore take
\begin{align}
 R(t)=\min\left\{\frac{\epsilon}{e\|P(t)\|_\infty}
            \exp(c\epsilon^{-4/5}),\,r_0\right\}.
\end{align}
Here $R(t)=r_0$ if $P(t)=0$. With $\delta=\epsilon^{6/5}$, the separate bounds give $\delta^{1/2}K_1(t)\lesssim c^2$ and $K_2(t)/\delta\lesssim c$ when $R(t)>e r_*$. In the remaining range these quantities are $O(\epsilon^{8/5})$ and $O(\epsilon^{4/5})$, respectively. Choosing $c$ and $\epsilon$ sufficiently small gives the required absorption.

Writing $\|G\|_{\dot H^{-1}}^2=\|G^r\|_{\dot H^{-1}}^2+\|G^\theta\|_{\dot H^{-1}}^2$ and using $\delta\le1$, we obtain
\begin{align*}
 \partial_t\big(\|J\|_2^2+\epsilon^{6/5}\|\Omega\|_2^2\big)
 &\lesssim\frac{\epsilon^{3/5}\|\Gamma\|_\infty+1}{R(t)^2}
   \int_{r\ge R(t)/2}\big(|J|^2+\delta|\Omega|^2\big)\\
 &\quad+\frac{\|\Gamma\|_\infty^2}{R(t)^2}
   \int_{r\ge R(t)}\left|\nabla\frac{u^r}{r}\right|^2+\|G\|_{\dot H^{-1}}^2.
\end{align*}
For the first exterior term we may take the full integral or use
\begin{align*}
 \frac{1}{R(t)^2}\int_{r\ge R(t)/2}\big(|J|^2+\delta|\Omega|^2\big)
 &\lesssim\frac{1}{R(t)^4}\int\big(|\omega^r|^2+\delta|\omega^\theta|^2\big)
 \lesssim\frac{\|\nabla u\|_2^2}{R(t)^4}.
\end{align*}
For the second term, the full integral is bounded by $\|\Omega\|_2^2$ by \cite[Lemma~2.1]{Wei16}. On $r\ge R(t)$ we also have $|\nabla(u^r/r)|\le r^{-1}(|\nabla u^r|+|u^r/r|)\lesssim R(t)^{-1}|\nabla u|$. Finally, the maximum principle for $\Gamma$ gives $\|\Gamma(t)\|_\infty\le M$, where $M=\|\Gamma_0\|_\infty+\|rF^\theta\|_{L^1_tL^\infty_x}$. All time norms in what follows are over $(0,T)$.

Combining the two bounds gives
\begin{align}
 &\partial_t\big(\|J\|_2^2+\epsilon^{6/5}\|\Omega\|_2^2\big)\notag\\
 &\qquad\lesssim\min\left\{\frac{\mathcal A}{R(t)^2}
       \big(\|J\|_2^2+\epsilon^{6/5}\|\Omega\|_2^2\big),
       \frac{\mathcal B}{R(t)^4}\|\nabla u\|_2^2\right\}+\|G\|_{\dot H^{-1}}^2,
\end{align}
where $\mathcal A=1+\epsilon^{3/5}M+\epsilon^{-6/5}M^2$ and $\mathcal B=1+\epsilon^{3/5}M+M^2$. Put
\begin{align}
 E(t)=\|J(t)\|_2^2+\epsilon^{6/5}\|\Omega(t)\|_2^2.
\end{align}
It suffices to bound $\sup_{t<T}E(t)$. Once this bound is available, the standard continuation argument in the proof of \cite[Lemma~3.1]{CFZ17} applies with the given smooth forcing.

When $R(t)=r_0$, we use the second bound in the minimum. Otherwise the estimate for $P$ gives $R(t)\gtrsim\epsilon e^{c\epsilon^{-4/5}}\|\nabla u\|_2^{-1/2}\|J\|_2^{-1/2}$. Interpolating the two bounds by $\min\{a,b\}\le a^{2/3}b^{1/3}$ gives, in this case,
\begin{align*}
 \partial_t E
 &\lesssim \mathcal A^{2/3}\mathcal B^{1/3}
       R(t)^{-8/3}\|\nabla u\|_2^{2/3}E^{2/3}+\|G\|_{\dot H^{-1}}^2\\
 &\lesssim \mathcal A^{2/3}\mathcal B^{1/3}\epsilon^{-8/3}
       e^{-c\epsilon^{-4/5}}\|\nabla u\|_2^2 E^{4/3}+\|G\|_{\dot H^{-1}}^2.
\end{align*}
Combining the two cases, we obtain
\begin{align}
 \partial_t E\lesssim\|\nabla u\|_2^2\max\{D_1E^{4/3},D_2\}+\|G\|_{\dot H^{-1}}^2,
\end{align}
where $D_1=\mathcal A^{2/3}\mathcal B^{1/3}\epsilon^{-8/3}e^{-c\epsilon^{-4/5}}$ and $D_2=\mathcal B r_0^{-4}\ge1$. Divide by $\max\{D_1E^{4/3},D_2\}$ and integrate in time. By the energy inequality for $u$, a sufficient condition for $E$ to remain bounded is
\begin{align*}
 C\big(\|u_0\|_2^2+\|F\|_{L^2_t\dot H^{-1}}^2+\|G\|_{L^2_t\dot H^{-1}}^2\big)
 &<\int_{E(0)}^\infty\frac{ds}{\max\{D_1s^{4/3},D_2\}}\\
 &=\begin{cases}
 \dfrac{3}{D_1E(0)^{1/3}}, & E(0)>(D_2/D_1)^{3/4},\\[3pt]
 \dfrac{4}{D_1^{3/4}D_2^{1/4}}-\dfrac{E(0)}{D_2},& E(0)\le(D_2/D_1)^{3/4}.
 \end{cases}
\end{align*}
It therefore suffices that
\begin{align*}
 \big(\|u_0\|_2^2+\|G\|_{L^2_t\dot H^{-1}}^2+\|F\|_{L^2_t\dot H^{-1}}^2\big)
 \big(D_1E(0)^{1/3}+D_1^{3/4}D_2^{1/4}\big)\le c
\end{align*}
for a sufficiently small universal $c>0$.
Absorbing the inverse powers of $\epsilon$ into the exponential, we see that it suffices to have
\begin{align*}
 e^{c\epsilon^{-4/5}}
 &\gtrsim\big(\|u_0\|_2^2+\|G\|_{L^2_t\dot H^{-1}}^2+\|F\|_{L^2_t\dot H^{-1}}^2\big)
 \big(1+\|\Gamma_0\|_\infty^2+\|rF^\theta\|_{L^1_tL^\infty_x}^2\big)\\
 &\qquad\times\big((\|J_0\|_2^2+\|\Omega_0\|_2^2)^{1/3}+r_0^{-1}\big).
\end{align*}
Consequently, we may take
\begin{align}
 \epsilon=c\big[\log(C_1+C_2/r_0)\big]^{-5/4},
\end{align}
where, for a sufficiently large universal $C$,
\begin{equation}
\begin{aligned}
 C_1&=e+C\big(\|u_0\|_2^2+\|G\|_{L^2_t\dot H^{-1}}^2+\|F\|_{L^2_t\dot H^{-1}}^2\big)\\
    &\qquad\times\big(1+\|\Gamma_0\|_\infty^2+\|rF^\theta\|_{L^1_tL^\infty_x}^2\big)
          \big(\|J_0\|_2^2+\|\Omega_0\|_2^2\big)^{1/3},\\
 C_2&=C\big(\|u_0\|_2^2+\|G\|_{L^2_t\dot H^{-1}}^2+\|F\|_{L^2_t\dot H^{-1}}^2\big)
          \big(1+\|\Gamma_0\|_\infty^2+\|rF^\theta\|_{L^1_tL^\infty_x}^2\big).
\end{aligned}
\end{equation}
We may enlarge $C_2$ to be positive. For the last assertion of Corollary~\ref{cor:conditional regularity}, choose $r_0<\min\{1,r_1\}$ sufficiently small. Since $\log(C_1+C_2/r_0)/(1+\log(r_1/r_0))\to1$ as $r_0\downarrow0$, the factor $1/2$ in the hypothesis gives \eqref{eq:smallness criterion}.

\nocite{*}
\bibliographystyle{amsalpha}
\bibliography{bibliography}

@book{Ste70,
  author    = {Stein, Elias M.},
  title     = {Singular Integrals and Differentiability Properties of Functions},
  series    = {Princeton Mathematical Series},
  volume    = {30},
  publisher = {Princeton University Press},
  year      = {1970},
  address   = {Princeton, NJ}
}

@article{Har25,
  author  = {Hardy, G. H.},
  title   = {Notes on some points in the integral calculus, {LX}. {An} inequality between integrals},
  journal = {Messenger of Mathematics},
  volume  = {54},
  pages   = {150--156},
  year    = {1925}
}

@article{Muc72,
  author  = {Muckenhoupt, Benjamin},
  title   = {{Hardy}'s inequality with weights},
  journal = {Studia Mathematica},
  volume  = {44},
  number  = {1},
  pages   = {31--38},
  year    = {1972},
  doi     = {10.4064/sm-44-1-31-38}
}

@article{CFZ17,
  author  = {Chen, Hui and Fang, Daoyuan and Zhang, Ting},
  title   = {Regularity of {3D} axisymmetric {Navier--Stokes} equations},
  journal = {Discrete and Continuous Dynamical Systems},
  volume  = {37},
  number  = {4},
  pages   = {1923--1939},
  year    = {2017},
  doi     = {10.3934/dcds.2017081}
}

@article{LZ17,
  author  = {Lei, Zhen and Zhang, Qi S.},
  title   = {Criticality of the axially symmetric {Navier--Stokes} equations},
  journal = {Pacific Journal of Mathematics},
  volume  = {289},
  number  = {1},
  pages   = {169--187},
  year    = {2017},
  doi     = {10.2140/pjm.2017.289.169}
}

@article{Wei16,
  author  = {Wei, Dongyi},
  title   = {Regularity criterion to the axially symmetric {Navier--Stokes} equations},
  journal = {Journal of Mathematical Analysis and Applications},
  volume  = {435},
  number  = {1},
  pages   = {402--413},
  year    = {2016},
  doi     = {10.1016/j.jmaa.2015.09.088}
}

@book{Ste93,
  author    = {Stein, Elias M.},
  title     = {Harmonic Analysis: Real-Variable Methods, Orthogonality, and Oscillatory Integrals},
  series    = {Princeton Mathematical Series},
  volume    = {43},
  publisher = {Princeton University Press},
  address   = {Princeton, NJ},
  year      = {1993},
  note      = {With the assistance of Timothy S. Murphy}
}

@misc{Pal26,
  author       = {Palasek, Stan},
  title        = {A logarithmic regularity criterion for the axisymmetric {Navier--Stokes} equations},
  howpublished = {arXiv:2610.29012 [math.AP]},
  year         = {2026},
  doi          = {10.48550/arXiv.2610.29012}
}

@misc{Zho26,
  author       = {Zhou, Daoguo},
  title        = {A special {Hardy} estimate in the axisymmetric swirl problem},
  howpublished = {arXiv:2610.31435 [math.AP]},
  year         = {2026},
  doi          = {10.48550/arXiv.2610.31435}
}

@misc{SY26,
  author       = {Shaimerdenov, Yerkin and Yessirkegenov, Nurgissa},
  title        = {Near-Critical Asymptotics and Radial Sharpness
                  for a Two-Weight {Hardy} Inequality},
  howpublished = {arXiv:2611.02328 [math.AP]},
  year         = {2026},
  doi          = {10.48550/arXiv.2611.02328}
}

@misc{Das26,
  author        = {Das, Suman},
  title         = {Critical Resonance and the Radial Branch in
                   {Maz'ya}'s Weighted {Hessian}--Gradient Inequality},
  year          = {2026},
  eprint        = {2611.09009},
  archivePrefix = {arXiv},
  primaryClass  = {math.AP},
  url           = {https://arxiv.org/abs/2611.09009}
}

\bigskip

\noindent
{\small\textsc{Department of Mathematics, Princeton University,
Princeton, NJ 08544, USA}}

\smallskip

\noindent
{\small\textit{Email address:}
\href{mailto:mc5366@princeton.edu}{\texttt{mc5366@princeton.edu}}}

\end{document}